\documentclass[11pt]{article}
\usepackage{hyperref}
\usepackage{amsfonts}
\usepackage{enumerate}
\usepackage{enumitem}
\usepackage{graphicx}
\usepackage{booktabs} 
\usepackage[table,xcdraw]{xcolor} 
\usepackage{mathtools}
\usepackage{setspace}
\usepackage{eurosym}
\usepackage{tabularx} 
\usepackage{adjustbox} 
\usepackage{comment}
\usepackage{color}
\usepackage{array}
\usepackage[font={small}]{caption}
\usepackage{amsmath}
\usepackage{amssymb}
\usepackage{pifont}
\usepackage{graphics}
\usepackage{shortvrb}
\usepackage{epsf}
\usepackage{rotating}
\usepackage{wasysym}
\usepackage{multirow}
\usepackage{empheq}
\usepackage{acronym}
\usepackage{epstopdf}
\usepackage{flushend}
\usepackage{float}
\usepackage{subcaption}
\usepackage{lineno}
\usepackage{upgreek}
\usepackage{amsthm}
\usepackage{pgfplots}
\usepgfplotslibrary{groupplots}

\theoremstyle{definition}

\newcolumntype{L}{>{\raggedright\arraybackslash}X}
\graphicspath{{./figs/}}
\DeclareGraphicsExtensions{.pdf}

\begin{document}
\begin{center}
{\large\bf {
Mathematical Modeling of Structural Vibrations with Memory Effects}}

\vskip.20in

Ioannis Dassios$^{1*}$

\vspace{2mm}
\footnotesize
$^1$Aristotle University of Thessaloniki, Greece

\vspace{2mm}
$^*$An Undergraduate Research Problem in Differential Equations
\end{center}

{\footnotesize
\noindent
\textbf{Abstract:} In civil engineering, understanding
how buildings, bridges, and other structures respond
to external forces, such as earthquakes and wind,
is important for ensuring their safety and structural
performance. An important aspect of this response
is damping, which describes the dissipation of
energy during structural motion. Classical mathematical
models describe damping in terms of the instantaneous
velocity of the structure. However, in structures
containing certain materials or damping devices,
the response may also depend on the previous history
of motion. The proposed research aims to investigate
how such effects can be incorporated into mathematical
models of structural dynamics through fractional
operators. These operators extend the classical
concept of differentiation to noninteger orders.
The main research questions concern the conditions
under which the resulting differential equations
admit solutions, whether these solutions are unique,
and how they can be determined. Particular interest
is given to the influence of the selected fractional
operator and the structural parameters on the
solvability and dynamic response of the system.

\section{Introduction}

The mathematical modelling of structural dynamical systems
plays a fundamental role in civil engineering, particularly
in the analysis of structural vibrations, seismic responses,
and the dynamic behaviour of buildings and bridges.
The classical structural dynamical system is described
by the second-order dynamical system
\[
\mathbf{M}\mathbf{Y}''(t)
+\mathbf{C}\mathbf{Y}'(t)
+\mathbf{K}\mathbf{Y}(t)
=\mathbf{F}(t),
\]
where $\mathbf{M},\mathbf{C},\mathbf{K}\in
\mathbb{R}^{m\times m}$ denote the mass, damping,
and stiffness matrices, respectively,
$\mathbf{Y}(t)\in\mathbb{R}^{m}$ represents the
displacement vector, and $\mathbf{F}(t)\in\mathbb{R}^{m}$
denotes the vector of external forces.
The first term describes inertial effects, the second
accounts for energy dissipation, and the third represents
the restoring forces associated with structural deformation. Together with appropriate initial conditions, these equations provide the standard framework for analysing structural vibrations and transient response, see \cite{Chopra2023,Aenlle2024}. 
The analysis of structural systems with singular
mass matrices has also received attention
\cite{Inaudi2024,Wang2023,Zhou2022},
particularly through exact and approximate
model reduction methods focusing on modal
properties and frequency responses.
Differential-algebraic systems, which arise
as a special case of singular dynamical systems,
have also been investigated in structural
dynamics, including the modelling of damping
devices and structure-preserving numerical
methods \cite{Zhang2022,Gugercin2020}.
The mathematical theory of differential-algebraic
equations is presented in \cite{KunkelMehrmann}.
These studies concern classical dynamical
systems without fractional-order operators.
Fractional calculus extends the classical theory of
differential equations by introducing operators of
noninteger order. The existence, uniqueness, and
representation of solutions to fractional differential
equations have been extensively investigated
\cite{Diethelm2010}, including singular fractional
dynamical systems \cite{DassiosBaleanu2018}.
Further developments include the spectral analysis
of primal and dual singular fractional systems
\cite{DassiosMilano2024}. Fractional differentiation
of periodic functions has also been studied within
the Fourier framework \cite{KhanLambMcBride2011},
while numerical methods for fractional differential
equations must account for the nonlocal character
of fractional differentiation and the regularity
properties of solutions \cite{Garrappa2018}. Furthermore,
Zeng et al. \cite{ZengMaoKarniadakis2017}
developed a generalized spectral collocation method
for the numerical approximation of fractional
differential equations with end-point singularities,
rather than analytical solution representations.
In this work, we consider a generalization of this system
by replacing the first-order derivative in the classical
viscous damping term with a fractional operator.
The resulting generalized fractional structural
dynamical system takes the form
\begin{equation}\label{eq1}
\mathbf{M}\mathbf{Y}''(t)
+\mathbf{C}\mathcal{D}^{\alpha}\mathbf{Y}(t)
+\mathbf{K}\mathbf{Y}(t)
=\mathbf{F}(t),
\end{equation}
where $\mathcal{D}^{\alpha}$ denotes a fractional
operator of order $\alpha$,
$\mathbf{M},\mathbf{C},\mathbf{K}\in
\mathbb{R}^{n\times m}$,
$\mathbf{Y}(t)\in\mathbb{R}^{m}$, and
$\mathbf{F}(t)\in\mathbb{R}^{n}$.
The introduction of fractional-order damping allows
the system to incorporate memory-dependent effects,
where the present structural response depends on
the history of motion rather than solely on the
instantaneous velocity.
The fractional order $\alpha$ provides additional
flexibility in describing memory-dependent behaviour,
particularly in structures containing viscoelastic
materials and damping devices. 
Different fractional operators introduce different
memory kernels, allowing the mathematical model
to represent distinct types of history-dependent
structural responses. The ability of fractional operators to incorporate
memory effects has already been exploited in a wide
range of applications across science and engineering.
Examples include, among others, the mathematical
modelling of memristors,
electricity markets,
and the design of fractional-order controllers
\cite{DassiosMilanoMemristor,DassiosElectricityMarkets,TzounasFractionalControl,DassiosFractionalControl}. These applications
demonstrate the potential of fractional operators
for modelling and analysing dynamical systems
whose behaviour depends on their past history.
We consider three fractional formulations
based on the Caputo \cite{DassiosBaleanu2018,Kaczorek2015},
Weyl \cite{Duan2022}, and trigonometric-kernel
\cite{Dassios2026} fractional operators. The Caputo derivative incorporates power-law memory
and allows the use of classical initial conditions,
making it particularly suitable for transient
structural vibrations and viscoelastic damping.
The Weyl derivative accounts for the entire past
history of the system and possesses convenient
frequency-domain properties, making it appropriate
for investigating harmonic vibrations and resonance.
Finally, the trigonometric-kernel fractional operators,
involving sine and cosine memory kernels, provide
alternative representations of history-dependent
behaviour.
Their rational Laplace-transform representations
offer additional possibilities for the analytical
investigation of structural dynamical systems.
An important feature of the proposed formulation is
that the coefficient matrices may be square or non-square.
In the square case \(n=m\), the mass matrix $\mathbf{M}$ may have
$\operatorname{rank}(\mathbf{M})<m$, allowing the study
of singular structural dynamical systems, while the
nonsingular case is also included. In both singular and non-square cases, additional
solvability conditions may arise, and not every
initial condition is necessarily admissible.
In such cases, optimization methods may also be
required to determine suitable initial conditions
or approximate solutions when exact solutions
do not exist \cite{DassiosBaleanu2021,DassiosFountoulakisGondzio2015}.
The proposed research focuses on establishing
conditions for the existence and uniqueness of
solutions and investigating how these solutions
can be obtained. Particular attention is given
to the characterization of admissible initial
conditions and histories in singular and non-square
systems, as well as to the influence of the choice
of fractional operator on the solvability properties
and dynamic response of the system.
Fractional derivatives have been applied to structural
dynamical systems in several studies, particularly
for the analysis of viscoelastic damping and vibration
control. Pawlak and Lewandowski \cite{Pawlak2013}
investigated structures with viscoelastic dampers
and developed a continuation method for solving
the corresponding nonlinear eigenvalue problem.
Lewandowski \cite{Lewandowski2016} considered
second-order structural systems with fractional
damping, including singular mass matrices, and
proposed an approximate method for determining
natural frequencies, damping ratios, and vibration
modes. These studies focus primarily on the
dynamic characteristics of structural systems. More recently, Genovese and Muscolino
\cite{Genovese2025} developed a time-domain method
for analysing structures equipped with fractional
viscoelastic solid and fluid dampers.
Sofi and Muscolino \cite{Sofi2025} investigated
the reliability sensitivity of frame structures
with external fractional viscoelastic dampers
under seismic excitation. Furthermore,
reliability-based topology optimization of
fractionally damped structures under nonstationary
random excitation was investigated in
\cite{Topology2023}. These contributions
demonstrate the relevance of fractional damping
in structural engineering, with particular
emphasis on numerical analysis, structural
reliability, and optimization. From a mathematical perspective, Dassios and
Baleanu \cite{DassiosBaleanu2018} studied
singular fractional differential systems with
square singular and non-square coefficient matrices,
establishing solvability results for different
fractional derivatives. Their investigation,
however, concerns first-order fractional systems
rather than the second-order structural dynamics
considered here.  
Motivated by the above studies, the proposed research
aims to investigate generalized second-order fractional
structural dynamical systems, including singular
and non-square cases. Of particular interest is
how the choice of fractional operator and the
properties of the coefficient matrices affect
the existence, uniqueness, and behaviour of the
solutions.

\section{Mathematical Modeling and Research Objectives}

We denote by
\begin{equation}\label{eq2}
\mathbf{P}_{\alpha}(s)
=s^{2}\mathbf{M}
+\phi_{\alpha}(s)\mathbf{C}
+\mathbf{K}
\end{equation}
the pencil associated with system \eqref{eq1},
where $\phi_{\alpha}(s)$ denotes the transform
symbol corresponding to the selected fractional operator.
\\\\
\noindent\textbf{Definition 2.1.}
The matrix function \eqref{eq2} is called
\begin{itemize}
\item \emph{regular} if $n=m$ and
\begin{equation}\label{eq3}
\det\mathbf{P}_{\alpha}(s)\not\equiv0;
\end{equation}

\item \emph{singular} if $n\neq m$, or if $n=m$
and
\[
\det\mathbf{P}_{\alpha}(s)\equiv0.
\]
\end{itemize}
Let $\mathcal{L}\{\cdot\}$ denote the Laplace transform, and set
$\mathbf{Z}(s)=\mathcal{L}\{\mathbf{Y}(t)\}$ and
$\widetilde{\mathbf{F}}(s)=\mathcal{L}\{\mathbf{F}(t)\}$.
Using
\[
\mathcal{L}\{\mathbf{Y}''(t)\}
=s^2\mathbf{Z}(s)-s\mathbf{Y}(0)-\mathbf{Y}'(0),
\]
and writing the Laplace transform of the fractional
operator in the general form
\[
\mathcal{L}\{\mathcal{D}^{\alpha}\mathbf{Y}(t)\}
=
\phi_\alpha(s)\mathbf{Z}(s)
-\boldsymbol{\eta}_\alpha(s),
\]
where $\phi_\alpha(s)$ and
$\boldsymbol{\eta}_\alpha(s)$ depend on the
fractional operator under consideration, applying
the Laplace transform to \eqref{eq1} gives
\[
\mathbf{M}\bigl(s^2\mathbf{Z}(s)
-s\mathbf{Y}(0)-\mathbf{Y}'(0)\bigr)
+
\mathbf{C}\bigl(\phi_\alpha(s)\mathbf{Z}(s)
-\boldsymbol{\eta}_\alpha(s)\bigr)
+
\mathbf{K}\mathbf{Z}(s)
=
\widetilde{\mathbf{F}}(s).
\]
Rearranging terms yields
\[
\bigl(s^2\mathbf{M}
+\phi_\alpha(s)\mathbf{C}
+\mathbf{K}\bigr)\mathbf{Z}(s)
=
\widetilde{\mathbf{F}}(s)
+\mathbf{M}\bigl(s\mathbf{Y}(0)+\mathbf{Y}'(0)\bigr)
+\mathbf{C}\boldsymbol{\eta}_\alpha(s).
\]
Since the initial conditions are unspecified, we introduce
the unknown constant vectors
\[
\mathbf{G}_1=\mathbf{M}\mathbf{Y}(0),
\qquad
\mathbf{G}_0=\mathbf{M}\mathbf{Y}'(0),
\]
where $\mathbf{G}_0,\mathbf{G}_1\in\mathbb{R}^{n\times 1}$.
Consequently, the time-domain system \eqref{eq1}
can be expressed in the Laplace domain as
\begin{equation}\label{eq5}
\mathbf{P}_\alpha(s)\mathbf{Z}(s)
=\mathbf{H}_\alpha(s),
\end{equation}
where
\[
\mathbf{P}_\alpha(s)
=s^2\mathbf{M}+\phi_\alpha(s)\mathbf{C}+\mathbf{K},
\]
and
\[
\mathbf{H}_\alpha(s)
=
\widetilde{\mathbf{F}}(s)
+s\mathbf{G}_1+\mathbf{G}_0
+\mathbf{C}\boldsymbol{\eta}_\alpha(s).
\]
For \eqref{eq5}, the following cases are distinguished:

\begin{itemize}
\item If $n=m$ and the pencil is regular, the
algebraic system has a unique solution for every
admissible right-hand side.

\item If $n>m$ and the pencil has full column rank,
the algebraic system has a unique solution if the
right-hand side satisfies the compatibility conditions;
otherwise, it has no solution.

\item If the pencil is rank-deficient and the
algebraic system is consistent, it has infinitely
many solutions.

\item If $n<m$, a unique algebraic solution is
impossible. The system has either infinitely many
solutions or no solution.
\end{itemize}

The Laplace-domain representation \eqref{eq5}
allows us to investigate the existence and uniqueness
of solutions through the corresponding algebraic
system. In particular, when the pencil is regular,
or when $n>m$ and the pencil has full column rank,
with the necessary compatibility conditions satisfied,
the algebraic system admits a unique solution. However, particularly in the square case with a
singular mass matrix $\mathbf{M}$ and in the
non-square case, the existence of a solution in
the Laplace domain does not necessarily guarantee
the existence of a solution in the time domain
satisfying the prescribed initial conditions.
This is due to the additional compatibility
conditions that may arise in these cases.
\\\\
\noindent\textbf{Remark 2.1.}
Consider the fractional matrix pencil $\mathbf{P}_\alpha(s)$
defined in \eqref{eq2}, where
$\mathbf{M},\mathbf{C},\mathbf{K}\in\mathbb{R}^{n\times m}$.
Let $\mathbb{K}_\alpha=\mathbb{C}(s,\phi_\alpha(s))$
denote the field generated by $s$ and
$\phi_\alpha(s)$ over $\mathbb{C}$.
Applying the Gauss--Jordan elimination method over
$\mathbb{K}_\alpha$, we distinguish the following cases:
\begin{enumerate}
\renewcommand{\labelenumi}{(\alph{enumi})}

\item If $\mathbf{P}_\alpha(s)$ is regular, then $n=m$,
and there exists an invertible matrix
$\mathbf{T}(s)\in\mathbb{K}_\alpha^{m\times m}$
such that
\begin{equation}\label{eq6}
\mathbf{T}(s)\mathbf{P}_\alpha(s)=\mathbf{A}(s),
\end{equation}
where $\mathbf{A}(s)\in\mathbb{K}_\alpha^{m\times m}$
is a diagonal matrix with nonzero diagonal elements.

\item If $\mathbf{P}_\alpha(s)$ is singular with $n>m$ and
\[
\operatorname{rank}_{\mathbb{K}_\alpha}
\mathbf{P}_\alpha(s)=m,
\]
then there exists an invertible matrix
$\mathbf{T}(s)\in\mathbb{K}_\alpha^{n\times n}$
such that
\begin{equation}\label{eq7}
\mathbf{T}(s)\mathbf{P}_\alpha(s)
=
\begin{bmatrix}
\mathbf{A}(s)\\
\mathbf{0}_{(n-m)\times m}
\end{bmatrix},
\end{equation}
where $\mathbf{A}(s)\in\mathbb{K}_\alpha^{m\times m}$
is a diagonal matrix with nonzero diagonal elements.

Partitioning $\mathbf{T}(s)$ as
\[
\mathbf{T}(s)=
\begin{bmatrix}
\mathbf{T}_1(s)\\
\mathbf{T}_2(s)
\end{bmatrix},
\]
where
\[
\mathbf{T}_1(s)\in\mathbb{K}_\alpha^{m\times n},
\qquad
\mathbf{T}_2(s)\in
\mathbb{K}_\alpha^{(n-m)\times n},
\]
we obtain
\[
\mathbf{T}_1(s)\mathbf{P}_\alpha(s)=\mathbf{A}(s),
\qquad
\mathbf{T}_2(s)\mathbf{P}_\alpha(s)
=\mathbf{0}_{(n-m)\times m}.
\]

\end{enumerate}

The above analysis provides a starting point for the
investigation of generalized fractional structural
dynamical systems. More specifically, the following
research tasks are proposed:

\begin{enumerate}

\item Investigate the different fractional operators
introduced in Section 1 and determine the corresponding
functions $\phi_\alpha(s)$ and
$\boldsymbol{\eta}_\alpha(s)$.

\item Establish conditions for the existence and
uniqueness of solutions of system \eqref{eq1},
considering square, singular, and non-square
coefficient matrices.

\item Characterize the admissible initial conditions
and, where necessary, the admissible histories of
the system. Investigate whether optimization methods
can be employed when exact solutions do not exist
or when solutions are not unique.

\item Investigate how solutions of system \eqref{eq1}
can be obtained for the different fractional operators
under consideration.

\item Establish conditions under which the system
is stable or unstable. Investigate how stability
depends on the mass, damping, and stiffness matrices,
the fractional order $\alpha$, and the choice of
fractional operator.

\item Consider examples of structural dynamical
systems and investigate how different fractional
operators influence the displacement response,
structural vibrations, and damping behaviour.

\end{enumerate}

\end{document}